\documentclass[a4paper,reqno]{amsart}
\usepackage{amssymb}
\usepackage[hidelinks]{hyperref}
\hypersetup{pdftitle={Exactness of semigroup crossed products},
  pdfauthor={Qing Meng}}

\newtheorem{theorem}{Theorem}[section]
\newtheorem{lemma}[theorem]{Lemma}
\newtheorem{corollary}[theorem]{Corollary}
\theoremstyle{definition}
\newtheorem{definition}[theorem]{Definition}
\newtheorem{example}[theorem]{Example}
\newtheorem*{remark}{Remark}
\numberwithin{equation}{section}

\newcommand{\C}{\mathbb C}
\newcommand{\Hil}{\mathcal H}
\newcommand{\K}{\mathcal K}
\newcommand{\cb}{\mathrm{cb}}

\begin{document}

\title{Exactness of reduced semigroup crossed products}
\author{Qing Meng}
\address{School of Mathematical Sciences, Qufu Normal University, Qufu,
Shandong 273165, China}
\email{mq@qfnu.edu.cn}
\subjclass[2020]{Primary 46L05, 46L55}
\keywords{Exactness, reduced semigroup crossed product, Schur multiplier,
quasi-lattice ordered group}

\begin{abstract}
Let $(G,P)$ be a quasi-lattice ordered group and let $\alpha$
be an action of $G$ on a nonzero unital $C^*$-algebra $A$. We characterise
exactness of the reduced semigroup crossed product
$A\rtimes_{\alpha,r}P$ by positive Schur $A$-multipliers of finite
propagation. We also show that $A\rtimes_{\alpha,r}P$ is exact
if and only if both $A$ and the reduced semigroup $C^*$-algebra
$C_r^*(P)$ are exact. For countable $G$, we identify exactness of $C_r^*(P)$
with property A of $P$ for the metric induced by any proper
right-invariant metric on $G$.
\end{abstract}

\maketitle

\section{Introduction}

The concept of Schur multipliers can be traced back to Schur's pioneering work in the early 1900s and is fundamentally rooted in the Hadamard product of matrices. Since then Schur multipliers have played a very important role in operator theory, the theory of Banach spaces, and operator space theory (see e.g. \cite{Grot, Paul, Pisi}). 

Exactness is a very important approximation property of $C^*$-algebras and is weaker than nuclearity. 
A discrete group $G$ is exact if its reduced group $C^*$-algebra
$C_r^*(G)$ is exact \cite{KiWa}. Ozawa \cite[Theorem 3]{Ozawa}
characterised exactness of $G$ by positive definite kernels supported
on finitely many diagonals. Dong and Ruan
\cite[Theorem 6.1]{DongRuan} obtained a characterisation for
countable discrete groups using uniformly bounded Schur multipliers.
McKee, Todorov and Turowska \cite{McKeeTodorovTurowska} developed
an operator-valued version of Schur multipliers. McKee and Turowska
\cite[Theorem 3.3]{McKeeTurowska} used these multipliers to
characterise exactness of reduced crossed products by discrete groups.

The research on group actions on $C^*$-algebras and the corresponding crossed products is at the core of the modern theory of operator algebras.
The construction of semigroup crossed products is a generalization of the theory of crossed products of $C^*$-algebras by automorphism groups. However, when the semigroup differs significantly from a group, many results about semigroup crossed products turn out to be drastically different from those in the classical case (see \cite{Mur91}).
Against this backdrop, whether one can characterize exactness of the reduced semigroup crossed product has become a meaningful question.

Moving beyond total orders on abelian groups, Nica \cite{Nica} introduced a broad class of partially ordered groups known as quasi-lattice ordered groups. Since then, semigroup crossed
products associated with such groups have been extensively studied.
In this paper, we consider exactness of the reduced crossed product by the positive cone $P$ of a quasi-lattice ordered group $(G,P)$.

The paper is organised as follows. Sections \ref{sec:schur} and \ref{sec:semigroups} recall Schur $A$-multipliers and semigroup crossed products. In Section \ref{sec:exactness}, we characterise
exactness of the reduced semigroup crossed product
$A\rtimes_{\alpha,r}P$ by positive Schur $A$-multipliers of finite
propagation. 

Let $\alpha$ be an action of $G$ on a nonzero unital $C^*$-algebra $A$.
The left translations on $P$ are isometries and need not be unitaries.
Li's compression formula \cite[Section 8.1]{Li} allows us to test all
matrix entries on a given diagonal using a single partial isometry.
For the converse, we use local matrix compressions and apply
$\alpha_z$ at the coordinate $z$ to obtain a map into a matrix algebra
over $\ell^\infty(P)\otimes_{\min}A$.

Theorem \ref{thm:exact} gives a semigroup analogue of the
Schur multiplier criterion of McKee and Turowska.
Their Definition 3.1(iv) imposes a finite-dimensionality condition
on each entire diagonal. Our criterion uses finite-rank entry maps
and a matrix factorisation at $(e,e)$. We prove directly that
$A\rtimes_{\alpha,r}P$ is exact if and only if both $A$ and $C_r^*(P)$
are exact. No countability or separability assumption is needed.
For countable $G$, the scalar criterion identifies exactness of
$C_r^*(P)$ with property A of $P$.

For countable $G$ and separable $A$, the implication that
exactness of both $A$ and $C_r^*(P)$ is sufficient can also be
deduced from groupoid results.
Indeed, put $D=C^*(1_{gP}:g\in G)\subseteq\ell^\infty(G)$, with the
left translation action, and $X=\operatorname{Spec}(D)$.
Li's full corner description
\cite[Corollary 3.10 and Section 8.1]{Li} identifies $C_r^*(P)$
and $A\rtimes_{\alpha,r}P$ with full corners of $D\rtimes_r G$
and $(A\otimes_{\min}D)\rtimes_r G$, respectively, using the
diagonal action in the latter case. Thus exactness of $C_r^*(P)$
implies exactness of $C_r^*(X\rtimes G)$ by Morita invariance.
The label map $X\rtimes G\to G$ is locally proper, since its
restriction to the reduction to any compact subset of $X$ has
compact inverse images of finite sets. Hence $X\rtimes G$ is
exact in the sense of Kirchberg and Wassermann
\cite[Theorem 10.8 and Corollary 10.9]{AD}.
Applying \cite[Theorem 6.14]{LaLonde} to the exact section algebra
$C_0(X,A)$ gives exactness of $(A\otimes_{\min}D)\rtimes_r G$,
and hence of its corner. Our proof in Section \ref{sec:exactness}
uses only the concrete regular representation and completely
positive maps.

\section{Schur \texorpdfstring{$A$}{A}-multipliers}
\label{sec:schur}

Let $X$ be a discrete set and let $A\subseteq B(\Hil)$ be a non-degenerate $C^*$-algebra.  Inner products are linear
in the second variable.
We denote by $\operatorname{CB}(A,B(\Hil))$ the space of all completely bounded linear maps from $A$ into $B(\Hil)$.
For a function
$\varphi:X\times X\to\operatorname{CB}(A,B(\Hil))$, set
\[
S_\varphi([a_{s,t}])=[\varphi(s,t)(a_{s,t})]
\]
on matrices with finite support, viewed as operators on
$\ell^2(X)\otimes\Hil$. We call $\varphi$ a \emph{Schur $A$-multiplier}
if $S_\varphi$ extends to a completely bounded map
\[
\K(\ell^2(X))\otimes_{\min} A
\longrightarrow
\K(\ell^2(X))\otimes_{\min} B(\Hil).
\]
We write $\|\varphi\|_{\mathfrak S}=\|S_\varphi\|_{\cb}$. If $S_\varphi$
is completely positive, we call $\varphi$ a \emph{positive Schur
$A$-multiplier}. We refer to \cite{McKeeTodorovTurowska,McKeeSkalski}
for characterisations of these multipliers. When $A=\C$, we use its
canonical representation on $\Hil=\C$, so that Schur $A$-multipliers
are the classical scalar Schur multipliers.

A scalar kernel $k:X\times X\to\C$ is \emph{positive definite} if
$[k(s,t)]_{s,t\in E}$ is positive for every finite $E\subseteq X$.
A positive definite kernel with $k(s,s)\leq 1$ is a positive scalar
Schur multiplier with $\|k\|_{\mathfrak S}\leq 1$. Indeed, on each
finite matrix corner, Schur multiplication by $k$ is completely
positive by the Schur product theorem, and its value at the identity
is the diagonal matrix with entries $k(s,s)$. Thus the finite corner
maps are completely contractive and extend by density.

\section{Reduced semigroup crossed products}
\label{sec:semigroups}

Let $G$ be a discrete group with identity $e$, and let $P\subseteq G$
be a subsemigroup containing $e$ such that
$P\cap P^{-1}=\{e\}$. The order on $G$ is defined by
$s\leq t$ if $s^{-1}t\in P$. The pair $(G,P)$ is \emph{quasi-lattice
ordered} if any two elements of $G$ with a common upper bound in $P$
have a least common upper bound in $P$. We write $s\vee t$ for this
upper bound when it exists.

Let $\alpha:G\to\operatorname{Aut}(A)$ be an action on a nonzero unital
$C^*$-algebra $A$, and fix a faithful unital representation
$\pi:A\to B(\Hil)$. On $\Hil_P=\ell^2(P)\otimes\Hil$, define
\[
\pi_P(a)(\delta_t\otimes\xi)
=\delta_t\otimes\pi(\alpha_{t^{-1}}(a))\xi,\qquad
\lambda_s(\delta_t\otimes\xi)=\delta_{st}\otimes\xi
\]
for $a\in A$, $s,t\in P$ and $\xi\in\Hil$. These operators satisfy
$\lambda_s\pi_P(a)=\pi_P(\alpha_s(a))\lambda_s$. The \emph{reduced
semigroup crossed product} $B=A\rtimes_{\alpha,r}P$ is the
$C^*$-subalgebra of $B(\Hil_P)$ generated by $\pi_P(A)$ and
$\{\lambda_s:s\in P\}$. For $A=\C$, this gives the reduced semigroup
$C^*$-algebra $C_r^*(P)$.

For $s\in P$, let $P_s:\Hil_P\to\Hil$ denote the coordinate map
$P_s(\delta_t\otimes\xi)=\delta_{s,t}\xi$.

\begin{lemma}\label{lem:monomials}
The linear span of $\{\pi_P(a)\lambda_u\lambda_v^*:a\in A,\ u,v\in P\}$
is dense in $B$. The matrix entries of these monomials satisfy
\begin{equation}\label{eq:monomials}
P_s\pi_P(a)\lambda_u\lambda_v^*P_t^*
=
\begin{cases}
\pi(\alpha_{s^{-1}}(a)),&t\in vP,\ s=uv^{-1}t,\\
0,&\text{otherwise}.
\end{cases}
\end{equation}
\end{lemma}

\begin{proof}
If $vP\cap wP=\varnothing$, then $\lambda_v^*\lambda_w=0$. Otherwise,
quasi-lattice order gives $vP\cap wP=rP$ for $r=v\vee w$, and hence
$\lambda_v^*\lambda_w=\lambda_{v^{-1}r}\lambda_{w^{-1}r}^*$. Together
with covariance, this shows that the indicated span is a
$*$-algebra containing the generators. Formula \eqref{eq:monomials}
follows by applying the monomial to $\delta_t\otimes\xi$.
\end{proof}

In particular, every block $P_sxP_t^*$ of an element $x\in B$ belongs
to $\pi(A)$. The norm of a finite sum of monomials is the supremum of
the norms of its finite compressions, each a matrix over $A$
represented faithfully. The reduced norm is therefore independent of
$\pi$.

Let $\Hil_G=\ell^2(G)\otimes\Hil$, let $J:\Hil_P\to\Hil_G$ be the
canonical inclusion, and let $U_g$ be left translation by $g$ on
$\Hil_G$. Define $\pi_G$ by the same formula as $\pi_P$, with
coordinates indexed by $G$.

The following lemma records Li's compression formula
\cite[Section 8.1]{Li} and the corresponding matrix block for the
coefficient representation.

\begin{lemma}\label{lem:translations}
For $g\in PP^{-1}$, set $t_g=e\vee g^{-1}$ and $s_g=gt_g$. Then
\[
L_g:=J^*U_gJ=\lambda_{s_g}\lambda_{t_g}^*\in B.
\]
For $a\in A$ and $s,t\in P$ with $st^{-1}=g$, one has
\begin{equation}\label{eq:translation-block}
P_s\pi_P(a)L_gP_t^*=\pi(\alpha_{s^{-1}}(a)).
\end{equation}
\end{lemma}

\begin{proof}
If $g=st^{-1}$ with $s,t\in P$, then $t$ is an upper bound of $e$
and $g^{-1}$ in $P$, so $t_g$ exists. For $q\in P$ one has $gq\in P$
if and only if $q\geq g^{-1}$, or equivalently $q\in t_gP$. In
particular, $s_g\in P$. Both $J^*U_gJ$ and
$\lambda_{s_g}\lambda_{t_g}^*$ send $\delta_q\otimes\xi$ to
$\delta_{gq}\otimes\xi$ when $q\in t_gP$, and to zero otherwise.
This also gives \eqref{eq:translation-block}.
\end{proof}

\section{Exactness of reduced semigroup crossed products}
\label{sec:exactness}

We use the characterisation of exactness by faithful nuclear
representations \cite[Definition 2.3.2]{BrownOzawa}. A completely positive
contraction is nuclear if it is a point-norm limit of compositions of
completely positive contractions through matrix algebras. In
particular, if a $C^*$-algebra $D$ is exact, every completely positive contraction
$D\to B(\mathcal L)$ is nuclear. Indeed, after choosing a faithful
nuclear representation of $D$ on a Hilbert space $\mathcal L_0$,
extend the map to $B(\mathcal L_0)$ by Arveson's extension theorem
and compose it with the matrix factorisations of the representation.

We now introduce the notion of exactness for semigroup dynamical
systems. Let $(G,P)$ be a quasi-lattice ordered group
and let $\alpha$ be an action of $G$ on a nonzero unital
$C^*$-algebra $A$. Fix a faithful unital representation
$\pi:A\to B(\Hil)$.

For $R\subseteq PP^{-1}$, write
\[
\Delta_R=\{(s,t)\in P\times P:st^{-1}\in R\}.
\]
A kernel on $P\times P$ is said to have \emph{finite propagation}
if it vanishes outside $\Delta_D$ for some finite
$D\subseteq PP^{-1}$. We use the same convention for Schur
$A$-multipliers.

\begin{definition}\label{def:exact}
The semigroup dynamical system $(A,P,\alpha)$ is \emph{exact} if, for
every finite $F\subseteq A$, finite $R\subseteq PP^{-1}$ and
$\varepsilon>0$, there is a positive Schur $A$-multiplier $\varphi$
of finite propagation such that
\begin{enumerate}
\item $\|\varphi\|_{\mathfrak S}\leq 1$.
\item Each map $\varphi(s,t)$ has finite rank, and $\varphi(e,e)$
factors through a matrix algebra by completely positive contractions.
\item For all $a\in F$ and $(s,t)\in\Delta_R$,
\begin{equation}\label{eq:approximation}
\big\|\varphi(s,t)(\alpha_{s^{-1}}(a))
       -\pi(\alpha_{s^{-1}}(a))\big\|<\varepsilon .
\end{equation}
\end{enumerate}
\end{definition}

The factorisation at $(e,e)$ gives matrix approximations to $\pi$.
It follows from Theorem \ref{thm:exact} below that this
definition is independent of the choice of the faithful
unital representation $\pi$.

Equivalently, one may use a net of multipliers with convergence uniform
on each $\Delta_R$ for every $a\in A$, by directing the triples
$(F,R,\varepsilon)$ by inclusion in the first two coordinates and
reverse order in the third. The finite propagation condition is compatible with uniform
approximation on the full diagonal $\Delta_{\{e\}}$. Indeed, if $P\ne\{e\}$, then $P$ is infinite, since the powers of any
$p\in P\setminus\{e\}$ are distinct by $P\cap P^{-1}=\{e\}$. Hence, if $\varphi$ has
finite support in $P\times P$, there exists $s\in P$ such that
$\varphi(s,s)=0$, and therefore
\[
\sup_{s\in P}
\|\varphi(s,s)(1_A)-I_{\mathcal H}\|\geq1.
\]
This explains the finite propagation condition in
Definition \ref{def:exact}.

The following lemma is a finite-coordinate version of the matrix
factorisation property of exact $C^*$-algebras. It is closely related
to Ozawa's approximation lemma \cite[Lemma 2]{Ozawa}. We include a
proof to obtain the factorisation needed below.

\begin{lemma}\label{lem:finite-coordinates}
Let $D\subseteq B(\ell^2(X)\otimes\Hil)$ be an exact unital
$C^*$-subalgebra containing the identity. Given a finite set
$E\subseteq D$ and $\varepsilon>0$, there exist completely positive
contractions
\[
v:B(\ell^2(X)\otimes\Hil)\longrightarrow M_n(\C),\qquad
u:M_n(\C)\longrightarrow B(\ell^2(X)\otimes\Hil)
\]
with \[\|uv(x)-x\|<\varepsilon\]
for all $x\in E$, and a finite $K\subseteq X$ such that \[v(T)=v(Q_K TQ_K)\]
for every $T\in B(\ell^2(X)\otimes\Hil)$. Here $Q_K$ is the projection onto $\ell^2(K)\otimes\Hil$.
\end{lemma}

\begin{proof}
Write $\mathcal L=\ell^2(X)\otimes\Hil$. By exactness, choose completely
positive contractions $v_0:D\to M_n(\C)$ and $u:M_n(\C)\to B(\mathcal L)$
such that
\[\|uv_0(x)-x\|<\varepsilon/2\]
for $x\in E$. Let $e_1,\ldots,e_n$ be the standard basis of $\C^n$
and let $e_{ij}$ be the associated matrix units. The map $v_0$ determines the positive functional
\[
\omega([x_{ij}])=\sum_{i,j=1}^n
\langle e_i,v_0(x_{ij})e_j\rangle
\]
for all $[x_{ij}]\in M_n(D)$. The convex hull of vector states of the faithful representation of
$M_n(D)$ on $\mathcal L^{\oplus n}$ is weak$^*$ dense in the state
space. This follows by separation, since the supremum of the vector
states on a self-adjoint element is the maximum of its spectrum.
The vectors can be chosen to have finite $X$-support by norm
approximation. If $\omega\ne0$, apply this density to
$\omega/\omega(1)$ and then multiply by $\omega(1)$. For $\omega=0$
take $\omega_1=0$. Thus $\omega$ can be approximated on the finite set
$\{e_{ij}\otimes x:x\in E\cup\{1\},\ 1\leq i,j\leq n\}$ by a finite
positive linear combination $\omega_1$ of such vector functionals.
Here we view $\omega_1$ as a functional on $M_n(B(\mathcal L))$.

The formula \[\langle e_i,v_1(T)e_j\rangle=\omega_1(e_{ij}\otimes T)\]
defines a completely positive map $v_1:B(\mathcal L)\to M_n(\C)$.
Indeed, if $[T_{pq}]\geq 0$ and $\xi_p\in\C^n$, then
\[\sum_{p,q}\langle \xi_p,v_1(T_{pq})\xi_q\rangle
=\omega_1(C^*[T_{pq}]C)\geq0,\]
where $C_{pi}=(\xi_p)_i$ and $C$ acts by scalar blocks on $\mathcal L$.
The union $K$ of the supports of the vectors defining $\omega_1$
is finite and \[
v_1(T)=v_1(Q_KTQ_K).
\] 
Since $M_n(\C)$ is finite-dimensional, entrywise approximation
implies norm approximation. Thus $v_1$ can be chosen arbitrarily
close to $v_0$ in norm on $E\cup\{1\}$. As $\|v_0(1)\|\leq 1$,
the map
\[
v=\frac{v_1}{\max\{1,\|v_1(1)\|\}}
\]
is a completely positive contraction and can be chosen
arbitrarily close to $v_0$ in norm on $E$. Taking this
approximation within $\varepsilon/2$ proves the assertion.
\end{proof}

\begin{theorem}\label{thm:exact}
Let $(G,P)$ be a quasi-lattice ordered group and let $\alpha$
be an action of $G$ on a nonzero unital $C^*$-algebra $A$. The following
conditions are equivalent.
\begin{enumerate}
\item[\textup{(i)}] $A\rtimes_{\alpha,r}P$ is exact.
\item[\textup{(ii)}] $(A,P,\alpha)$ is exact.
\item[\textup{(iii)}] $A$ is exact and for every finite
$R\subseteq PP^{-1}$ and $\varepsilon>0$ there is a positive definite
scalar kernel $k$ of finite propagation with $k(s,s)\leq 1$ for all
$s\in P$ and
\[
\sup_{(s,t)\in\Delta_R}|k(s,t)-1|<\varepsilon.
\]
\end{enumerate}
\end{theorem}

\begin{proof}
\textup{(i)} $\Rightarrow$ \textup{(ii)}.
Fix $F,R,\varepsilon$ as in Definition \ref{def:exact}. Apply
Lemma \ref{lem:finite-coordinates} to $B$ with the test set
\[
E=\{\pi_P(a)L_g:a\in F,\ g\in R\}
\]
and tolerance $\varepsilon/2$.
Let $\Theta=u\circ(v|_B)$ be the resulting completely positive contraction
and let $K\subseteq P$ be the associated finite set. Define
\begin{equation}\label{eq:phi}
\varphi(s,t)(b)
=P_s\Theta\bigl(\pi_P(\alpha_s(b))L_{st^{-1}}\bigr)P_t^*
\end{equation}
for all $s,t\in P$ and $b\in A$. Since $\Theta$ factors through $M_n(\C)$, each map $\varphi(s,t)$ has
rank at most $n^2$. At $s=t=e$, the formula gives the factorisation
of $\varphi(e,e)$ via $v\circ\pi_P$ and $y\mapsto P_eu(y)P_e^*$.

By covariance on $\Hil_G$ and Lemma \ref{lem:translations},
\begin{equation}\label{eq:covariance}
\pi_P(\alpha_s(b))L_{st^{-1}}=J^*U_s\pi_G(b)U_t^*J .
\end{equation}
For each finite $I\subseteq P$, the entrywise map
\[
[b_{s,t}]\longmapsto [J^*U_s\pi_G(b_{s,t})U_t^*J],
\]
$s,t\in I$, is completely positive, since it is the compression of
$[\pi_G(b_{s,t})]$ by the isometry
$\operatorname{diag}(U_s^*J)_{s\in I}$. Its range lies in $M_I(B)$ by
\eqref{eq:covariance}. Applying $\Theta$ entrywise and then compressing with
$V_I=\operatorname{diag}(P_s^*)_{s\in I}$ gives
\[
V_I^*\bigl[\Theta(J^*U_s\pi_G(b_{s,t})U_t^*J)\bigr]_{s,t\in I}V_I=[\varphi(s,t)(b_{s,t})]_{s,t\in I}.
\]
The resulting completely positive map sends
the unit to a diagonal matrix with entries
\[
P_s\Theta(1)P_s^*\leq I_\Hil.
\]
The finite corner maps are therefore completely contractive, and
$\varphi$ is a positive Schur $A$-multiplier of norm at most $1$.

The operator $\pi_P(\alpha_s(b))L_{st^{-1}}$ has entries only on the
$st^{-1}$-diagonal. Its compression to $\ell^2(K)\otimes\Hil$ is zero
if $st^{-1}\notin KK^{-1}$. Hence $\varphi$ has finite propagation.

Finally, let $a\in F$ and let $s,t\in P$ be such that
$g=st^{-1}\in R$. By \eqref{eq:phi} and
\eqref{eq:translation-block}, we have
\begin{align*}
&\big\|\varphi(s,t)(\alpha_{s^{-1}}(a))-\pi(\alpha_{s^{-1}}(a))\big\|\\
&=\big\|P_s\Theta\bigl(\pi_P(\alpha_s(\alpha_{s^{-1}}(a)))L_g\bigr)P_t^*-P_s\pi_P(a)L_gP_t^*\big\|\\
&=\big\|P_s\bigl(\Theta(\pi_P(a)L_g)-\pi_P(a)L_g\bigr)P_t^*\big\|\\
&\leq\big\|\Theta(\pi_P(a)L_g)-\pi_P(a)L_g\big\|<\varepsilon/2.
\end{align*}

\medskip
\textup{(ii)} $\Rightarrow$ \textup{(iii)}.
Taking $R=\{e\}$ in Definition \ref{def:exact} shows that the faithful
representation $\pi$ is a point-norm limit of the matrix factorisations
given by $\varphi(e,e)$. Thus $A$ is exact. Given $R$ and $\varepsilon$,
take $F=\{1_A\}$ and tolerance $\varepsilon/2$ in the definition. Fix a
unit vector $\xi\in\Hil$ and set
\[
k(s,t)=\langle\xi,\varphi(s,t)(1_A)\xi\rangle.
\]
Applying the Schur map to $[1_A]_{s,t\in I}$ for finite $I\subseteq P$
and compressing each block to $\xi$ shows that $k$ is positive
definite. Its diagonal is bounded by $1$, it has finite propagation,
and \eqref{eq:approximation} gives the required uniform estimate.

\medskip
\textup{(iii)} $\Rightarrow$ \textup{(i)}.
Fix a finite set $R\subseteq PP^{-1}$ and a tolerance $\eta>0$.
Choose $$0<\gamma<\min\{1/2,\eta/4\},$$ and take a kernel $k$ as in
\textup{(iii)} for $R\cup\{e\}$ and tolerance $\gamma$. Choose a finite set $D$ such that
$\operatorname{supp} k\subseteq\Delta_D$. Each row and column
contains at most $|D|$ nonzero entries. Since $|k(s,t)|\leq 1$ by
positive definiteness, the Schur test gives a bounded
operator $$T=[k(s,t)]$$ on $\ell^2(P)$. Its quadratic form is
nonnegative on finitely supported vectors, so $T\geq0$. The product of two operators
of finite propagation has finite propagation, since
$st^{-1}=(sq^{-1})(qt^{-1})$ for every intermediate coordinate $q$.
Polynomial approximation to $T^{1/2}$ therefore gives an operator
$Q$ of finite propagation satisfying $\|Q^*Q-T\|<\gamma$.

For each $s\in P$, set $r_s=\|Q\delta_s\|$. Since
$T=[k(s,t)]$ and $|k(s,s)-1|<\gamma$, we have
\[
\begin{aligned}
|r_s^2-1|
&\leq
\bigl|\langle\delta_s,(Q^*Q-T)\delta_s\rangle\bigr|
+|k(s,s)-1|\\
&\leq \|Q^*Q-T\|+|k(s,s)-1|
<2\gamma.
\end{aligned}
\]
In particular, $r_s^2>1-2\gamma>0$. Thus we may define $\zeta_s=Q\delta_s/r_s$
for all $s\in P$. Each $\zeta_s$ is a unit vector. Moreover, for $s,t\in P$,
\[
\begin{aligned}
r_sr_t\langle\zeta_s,\zeta_t\rangle-k(s,t)
&=\langle Q\delta_s,Q\delta_t\rangle
  -\langle\delta_s,T\delta_t\rangle\\
&=\langle\delta_s,(Q^*Q-T)\delta_t\rangle.
\end{aligned}
\]
Consequently, by the Cauchy--Schwarz inequality,
\[
\begin{aligned}
\bigl|\langle\zeta_s,\zeta_t\rangle-k(s,t)\bigr|
&\leq
|1-r_sr_t|\,|\langle\zeta_s,\zeta_t\rangle|+
\bigl|\langle\delta_s,(Q^*Q-T)\delta_t\rangle\bigr|\\
&\leq |1-r_sr_t|+\|Q^*Q-T\|.
\end{aligned}
\]
Since $1-2\gamma<r_s^2,r_t^2<1+2\gamma$ and $r_s,r_t>0$,
we obtain
\[
1-2\gamma<r_sr_t<1+2\gamma.
\]
Hence $|1-r_sr_t|<2\gamma$, and therefore
\[
\bigl|\langle\zeta_s,\zeta_t\rangle-k(s,t)\bigr|
\leq |1-r_sr_t|+\|Q^*Q-T\|<3\gamma.
\]

Writing $\widetilde k(s,t)=\langle\zeta_s,\zeta_t\rangle$, we have
\[
\sup_{(s,t)\in\Delta_R}|\widetilde k(s,t)-1|
\leq 3\gamma+\gamma<\eta.
\]
Choose a finite $D_Q\subseteq PP^{-1}$ supporting $Q$ in the sense
that $Q_{z,s}=0$ if $zs^{-1}\notin D_Q$. Put $L=D_Q^{-1}$.
Then $\zeta_s(z)\ne0$ implies $sz^{-1}\in L$, or equivalently $s\in Lz$.

Let $E_L=M_L(\ell^\infty(P)\otimes_{\min}A)$, where $M_L$ denotes
matrices indexed by $L$. For $x\in B$, write $x_{s,t}\in A$ for the
unique element with $\pi(x_{s,t})=P_sxP_t^*$. Define a map into
$\prod_{z\in P} M_L(A)$ by
\begin{equation}\label{eq:compression}
\Phi(x)(z)_{f,h}=
\begin{cases}
\alpha_z(x_{fz,hz}), & fz,hz\in P,\\
0, & \text{otherwise,}
\end{cases}
\end{equation}
for all $f,h\in L$. At each $z$, this map compresses to the coordinates in $Lz\cap P$,
pads the resulting matrix with zeros, and applies the automorphism
$\alpha_z$ entrywise. It is thus a completely positive contraction.
The evaluation map from $E_L$ to $\prod_{z\in P}M_L(A)$ is
isometric, as is seen by representing $\ell^\infty(P)$ diagonally
on $\ell^2(P)$ and $A$ faithfully on $\Hil$. We claim that
$\Phi(B)$ lies in its closed range.
Indeed, for $x=\pi_P(a)\lambda_u\lambda_v^*$, each entry in
\eqref{eq:compression} is a scalar indicator function of $z$ times
the fixed element $\alpha_{f^{-1}}(a)$. The indicator is determined
by $fz,hz\in P$, $hz\in vP$ and $f=uv^{-1}h$, by
\eqref{eq:monomials}. We used the identity
$\alpha_z\alpha_{(fz)^{-1}}=\alpha_{f^{-1}}$.
Lemma \ref{lem:monomials} and norm continuity give the range
assertion for all $x\in B$.

For $z\in P$, let $\rho_z:E_L\to B(\ell^2(L)\otimes\Hil)$ be the
representation obtained by evaluation at $z$, followed entrywise by
$\pi\circ\alpha_{z^{-1}}$. Define
$W:\Hil_P\to\bigoplus_{z\in P}(\ell^2(L)\otimes\Hil)$ by
\[
(W\xi)_z(f)=
\begin{cases}
\zeta_{fz}(z)\xi(fz), & fz\in P,\\
0, & \text{otherwise}.
\end{cases}
\]
For a given $s,z\in P$, there is at most one $f\in L$ with $s=fz$,
and such an $f$ exists whenever $\zeta_s(z)\ne 0$. Consequently,
\[
\|W\xi\|^2
=\sum_{s\in P}\|\xi(s)\|^2\sum_{z\in P}|\zeta_s(z)|^2
=\|\xi\|^2 .
\]
The map $\Psi(y)=W^*(\bigoplus_{z\in P}\rho_z(y))W$ is a completely
positive contraction.

For $s\in P$ and $\xi\in\mathcal H$, the definition of $W$ gives
\[
(WP_s^*\xi)_z(f)=
\begin{cases}
\zeta_s(z)\xi, & s=fz,\\
0, & \text{otherwise}.
\end{cases}
\]
In particular, this vector is supported at
$f=sz^{-1}$ when $sz^{-1}\in L$, and it is zero otherwise.

Let $x\in B$. If $sz^{-1},tz^{-1}\in L$, then
\eqref{eq:compression} gives
\[
\begin{aligned}
\rho_z(\Phi(x))_{sz^{-1},\,tz^{-1}}
&=\pi\!\left(
\alpha_{z^{-1}}
\bigl(\Phi(x)(z)_{sz^{-1},\,tz^{-1}}\bigr)
\right)\\
&=\pi\!\left(
\alpha_{z^{-1}}\bigl(\alpha_z(x_{s,t})\bigr)
\right)
=\pi(x_{s,t}).
\end{aligned}
\]
Therefore, for $\xi,\nu\in\mathcal H$,
\[
\begin{aligned}
\left\langle
\nu,P_s\Psi\Phi(x)P_t^*\xi
\right\rangle
&=
\sum_{z\in P}
\left\langle
(WP_s^*\nu)_z,\,
\rho_z(\Phi(x))(WP_t^*\xi)_z
\right\rangle\\
&=
\sum_{z\in P}
\overline{\zeta_s(z)}\zeta_t(z)
\left\langle\nu,\pi(x_{s,t})\xi\right\rangle\\
&=
\widetilde k(s,t)
\left\langle\nu,\pi(x_{s,t})\xi\right\rangle.
\end{aligned}
\]
Only finitely many terms contribute, since
$\operatorname{supp}\zeta_s\subseteq L^{-1}s\cap P$.
Since $\pi(x_{s,t})=P_sxP_t^*$, it follows that
\begin{equation}\label{eq:composition}
P_s\Psi\Phi(x)P_t^*
=
\widetilde k(s,t)P_sxP_t^*.
\end{equation}

The commutative algebra $\ell^\infty(P)$ is nuclear. Exactness
passes to minimal tensor products of exact algebras and to matrix
algebras, so $E_L$ is exact. By the observation at the beginning of
this section, $\Psi:E_L\to B(\Hil_P)$ is nuclear. If
$u_i v_i\to\Psi$ in point-norm through matrix algebras by completely
positive contractions, then $u_i(v_i\Phi)\to\Psi\Phi$ in point-norm.
Thus $\Psi\Phi$ is nuclear.

If $x=\pi_P(a)\lambda_u\lambda_v^*$ and $uv^{-1}\in R$, the difference
$\Psi\Phi(x)-x$ is supported on the $uv^{-1}$-diagonal. Its norm
equals the supremum of its block norms, since each nonzero column
has a single block and these blocks occur in distinct rows. By
\eqref{eq:composition} this norm is bounded by $\eta\|a\|$.

Given finitely many monomials, choose $R$ to contain their
diagonals. Taking $\eta$ arbitrarily small gives point-norm
approximation on their linear span. The maps $\Psi\Phi$ are
contractive and this span is dense in $B$, so the inclusion
$B\hookrightarrow B(\Hil_P)$ is a point-norm limit of nuclear
completely positive contractions. It is therefore nuclear, and
$B$ is exact.
\end{proof}

Applying Theorem \ref{thm:exact} with $A=\C$, we obtain the
following characterisation of exactness for $C_r^*(P)$.

\begin{corollary}\label{cor:scalar}
The algebra $C_r^*(P)$ is exact if and only if there is a net of
positive definite scalar kernels $k_i$ of finite propagation, with
$k_i(s,s)\leq 1$ for all $s\in P$, such that $k_i(s,t)\to 1$
uniformly on $\Delta_R$ for every finite $R\subseteq PP^{-1}$.
\end{corollary}

Combining condition \textup{(iii)} of Theorem \ref{thm:exact}
with Corollary \ref{cor:scalar}, we obtain the following result.

\begin{corollary}\label{cor:independence}
The reduced semigroup crossed product $A\rtimes_{\alpha,r}P$ is
exact if and only if both $A$ and $C_r^*(P)$ are exact.
\end{corollary}

\begin{remark}
Either of the two requirements in Definition \ref{def:exact}(2)
can be omitted if the other is retained. The proof of
\textup{(ii)} $\Rightarrow$ \textup{(iii)} uses only the
factorisation at $(e,e)$ from that condition. Conversely, suppose
we retain only the finite-rank requirement. Taking $R=\{e\}$ gives
a net of finite-rank completely positive contractions
$\theta_i=\varphi_i(e,e):A\to B(\Hil)$ converging pointwise in norm
to $\pi$. We verify exactness of $A$ directly.

Let $C$ be a $C^*$-algebra, let $J$ be a closed two-sided ideal
of $C$, and let $q:C\to C/J$ be the canonical quotient map.
To prove that $A$ is exact, it suffices to show that
\[
\ker(\mathrm{id}_A\otimes q)
=A\otimes_{\min}J
\]
by \cite[Theorem 3.9.1]{BrownOzawa}.
The inclusion $A\otimes_{\min}J
\subseteq\ker(\mathrm{id}_A\otimes q)$ is clear.
For the reverse inclusion, let
$x\in\ker(\mathrm{id}_A\otimes q)$.
Writing $\theta_i=\sum_j\omega_{ij}(\cdot)b_{ij}$ with
$\omega_{ij}\in A^*$ and $b_{ij}\in B(\Hil)$, we have
$(\omega_{ij}\otimes\mathrm{id}_C)(x)\in J$, since applying $q$
to this slice gives zero. Hence
\[
(\theta_i\otimes\mathrm{id}_C)(x)
=\sum_j b_{ij}\otimes(\omega_{ij}\otimes\mathrm{id}_C)(x)
\in B(\Hil)\otimes_{\min}J.
\]
By contractivity and density of the algebraic tensor product these
elements converge in norm to $(\pi\otimes\mathrm{id}_C)(x)$.
If $(h_\lambda)$ is a contractive approximate identity for $J$,
right multiplication by $1\otimes h_\lambda$ therefore converges
to the identity on this limit. Faithfulness of $\pi$ gives
$x=\lim_\lambda x(1_A\otimes h_\lambda)\in A\otimes_{\min}J$.
Thus $A$ is exact. The scalar kernel is obtained as in the
proof of Theorem \ref{thm:exact}.
\end{remark}

Combining Corollary \ref{cor:scalar} with the existing
characterisations of property A and nuclearity of uniform Roe
algebras, we obtain the following connection with coarse geometry.

\begin{corollary}
Suppose that $G$ is countable, and equip $P$ with the restriction
of a proper right-invariant metric on $G$. Then the following
conditions are equivalent.
\begin{enumerate}
\item[\textup{(i)}] $C_r^*(P)$ is exact.
\item[\textup{(ii)}] $P$ has property A.
\item[\textup{(iii)}] the uniform Roe algebra $C_u^*(P)$ is nuclear.
\end{enumerate}
\end{corollary}

\begin{proof}
For $r>0$, right invariance gives
\[
\{(s,t)\in P^2:d(s,t)\leq r\}
=\Delta_{R_r},\qquad
R_r=\{g\in PP^{-1}:d(g,e)\leq r\}.
\]
Properness makes $R_r$ finite, so balls of radius $r$ in $P$ have
at most $|R_r|$ points. Conversely, each $\Delta_R$ with $R$ finite
is controlled. Thus $P$ has bounded geometry and the two notions of
finite propagation agree. The kernels in Corollary \ref{cor:scalar}
are bounded by $1$ in modulus and define bounded operators by the Schur
test. They therefore give property A by the positive kernel criterion
\cite{Willett}. Conversely, property A gives normalised positive
definite kernels of finite propagation approximating $1$ uniformly on
controlled sets, which satisfy Corollary \ref{cor:scalar}.
The equivalence of \textup{(ii)} and \textup{(iii)} follows from
\cite[Theorem 5.3]{SkandalisTuYu}.
\end{proof}

\begin{corollary}\label{cor:group}
If $G$ and $A$ are exact, then $A\rtimes_{\alpha,r}P$ is exact.
In particular, exactness of $A\rtimes_{\alpha,r}G$ implies exactness
of $A\rtimes_{\alpha,r}P$.
\end{corollary}

\begin{proof}
The scalar implication is also recorded in
\cite[Proposition 9.13(i)]{AD}. For a direct proof, fix a finite
$R\subseteq PP^{-1}$ and $\varepsilon>0$. Apply
\cite[Theorem 3]{Ozawa} on $G$ with $R\cup\{e\}$ and
$0<\delta<\min\{1,\varepsilon/2\}$. For the resulting kernel $u$ put
$k=(1+\delta)^{-1}u|_{P\times P}$. Then $k$ is positive definite,
has finite propagation and satisfies $k(s,s)\leq1$ and
\[
\sup_{(s,t)\in\Delta_R}|k(s,t)-1|
\leq\frac{2\delta}{1+\delta}<\varepsilon.
\]
Thus $C_r^*(P)$ is exact by Corollary \ref{cor:scalar}. The conclusion now follows from Corollary \ref{cor:independence}.
For the last assertion, use the canonical copies of $A$ and
$C_r^*(G)$ in $A\rtimes_{\alpha,r}G$ and the permanence of exactness
under passage to $C^*$-subalgebras.
\end{proof}

We conclude this paper with some examples.

\begin{example}
For $(G,P)=(\mathbb Z,\mathbb N_0)$, one may take
$k_N(s,t)=\max\{1-|s-t|/N,0\}$ for positive integers $N$. These are Gram
kernels of the normalised indicators of $\{s,\ldots,s+N-1\}$ in
$\ell^2(\mathbb Z)$. They have finite propagation and converge
uniformly to $1$ on $\Delta_R$ for each finite $R\subseteq\mathbb Z$.
Corollary \ref{cor:scalar} therefore gives exactness of the
Toeplitz algebra $C_r^*(\mathbb N_0)$.
\end{example}

\begin{example}
Let $P$ be the free monoid generated by the two free generators of
$\mathbb F_2$. The pair $(\mathbb F_2,P)$ is quasi-lattice
ordered \cite{Nica}. Since $\mathbb F_2$ is exact \cite[Chapter 5]{BrownOzawa},
for every action
of $\mathbb F_2$ on a nonzero unital $C^*$-algebra $A$, the algebra
$A\rtimes_{\alpha,r}P$ is exact if and only if $A$ is exact.
\end{example}

\begin{example}
Let $P=\mathbb Q_{\geq0}=\{q\in\mathbb Q:q\geq0\}$, with
$\mathbb Q$ viewed as a discrete group with its usual order.
Then $(\mathbb Q,P)$ is quasi-lattice ordered, and the order interval
$[0,1]\cap P$ is infinite. This causes no difficulty, since the
propagation condition concerns finite sets of differences. Since $\mathbb Q$ is abelian
and hence exact, Corollary \ref{cor:group} applies to every action
of $\mathbb Q$ on a unital exact $C^*$-algebra.
\end{example}

\begin{example}
The last implication of Corollary \ref{cor:group} need not be
reversible when $P$ does not generate $G$. Let $\Gamma$ be a
non-exact discrete group \cite{Osajda}, and put
$G=\Gamma\times\mathbb Z$ and $P=\{e_\Gamma\}\times\mathbb N_0$.
An element with an upper bound in $P$ must have first coordinate
$e_\Gamma$. Thus two such elements with second coordinates $m,n$
have least upper bound $(e_\Gamma,\max\{0,m,n\})$ in $P$.
For $A=\C$, the semigroup algebra is the exact Toeplitz algebra,
whereas $C_r^*(G)$ contains a copy of $C_r^*(\Gamma)$ and hence
is not exact.
\end{example}

\section*{Funding}
This work was supported by the Shandong Provincial Natural Science
Foundation (No.\ ZR2024MA048).

\section*{Conflicts of interest}
The author declares no competing interests.

\section*{AI use statement}
The problems investigated in this paper arose from the author's research on approximation properties of semigroup crossed products. The author used ChatGPT (OpenAI) to discuss and develop
mathematical arguments and improve the writing. All mathematical arguments generated by AI were carefully examined and revised by the author, who takes full responsibility for the final manuscript.

\end{document}